\documentclass[a4paper,11pt]{article}
\usepackage{amssymb,amsmath,amsthm,amsfonts}
\usepackage{xr-hyper}
\usepackage{bookmark}
\usepackage{mathrsfs}
\usepackage{multirow}
\usepackage{graphicx}
\usepackage{authblk}
\usepackage{indentfirst}
\usepackage{multicol}
\usepackage{tabu}
\usepackage{url}
\usepackage{fancyhdr}
\usepackage[numbers]{natbib}
\usepackage[all]{xy}
\usepackage{mathtools}
\usepackage[english]{babel}
\usepackage{colortbl}
\usepackage{caption}
\usepackage{hyperref}\usepackage{subcaption}
\usepackage{float}\usepackage{enumitem}\usepackage{xcolor}\usepackage{tikz-cd}\usepackage{bm}
\usepackage{tikz}
\usetikzlibrary{arrows.meta, positioning}

\usepackage{booktabs}
\newtheorem{theorem}{Theorem}[section]

\newtheorem{proposition}[theorem]{Proposition}

\theoremstyle{definition}

\newcommand{\NT}{\ensuremath{\mathrm{N_2}}}
\newcommand{\OT}{\ensuremath{\mathrm{O_2}}}
\newcommand{\KH}{\ensuremath{K_{\mathrm H}}}
\newcommand{\Done}{\ensuremath{D_1}}
\newcommand{\Dinf}{\ensuremath{D_\infty}}
\newcommand{\invA}{\ensuremath{\text{\AA}^{-1}}}
\newcommand{\Du}{\ensuremath{\mathrm{cm^2\,s^{-1}}}}
\newcommand{\Rtwo}{\ensuremath{R^2}}

\newcommand{\one}{\mathbf{1}}

\newcommand{\tabhead}{\small\setlength{\tabcolsep}{4pt}\centering}
\bookmarksetup{depth=2}
\title{Multiscale geometric learning of metal--organic frameworks using metal-centered metric magnitude}
\hypersetup{pdftitle={Multiscale geometric learning of metal–organic frameworks using metal-centered metric magnitude},
  pdfauthor={Wanying Bi, Xiugui Liu, Zhigang Wang, and Jian Liu}}

\author[1,2]{Wanying Bi}
\author[3]{Xiugui Liu}
\author[4]{Zhigang Wang}
\author[1,2,*]{Jian Liu}
\affil[1]{School of Mathematical Sciences, Chongqing University of Technology, Chongqing 400054, China}
\affil[2]{Mathematical Science Research Center, Chongqing University of Technology, Chongqing 400054, China}
\affil[3]{School of Mathematical Sciences, Nankai University, Tianjin 300071, China}
\affil[4]{School of Mathematical Sciences, Harbin Normal University, Harbin 150025, China}
\affil[*]{\textup{Corresponding author\quad \href{mailto:liujian@cqut.edu.cn}{liujian@cqut.edu.cn}}}

\makeatletter
    \renewcommand*{\@fnsymbol}[1]{\ensuremath{\ifcase#1\or \dagger\or *\or *\or
   \mathsection\or \else\@ctrerr\fi}}
\makeatother
\date{}

\IfFileExists{SI.aux}{\externaldocument[si-][nocite]{SI}}{}
\newcommand{\SIref}[2]{\ifcsname r@si-#1\endcsname\ref{si-#1}\else#2\fi}

\begin{document}
\maketitle

\paragraph{Abstract}

Predicting gas adsorption and transport in metal–organic frameworks (MOFs) requires geometric descriptors that capture both pore connectivity and local atomic packing. In this work, we introduce metal-centered metric magnitude (MCMM), a multiscale geometric learning model that combines metric magnitude with persistent homology to predict nitrogen and oxygen adsorption and self-diffusion. Evaluated on eight prediction tasks involving 5,595 MOFs, MCMM achieved a mean test $R^2$ of 0.815 across four self-diffusion tasks, exceeding the reported averages of four existing methods. While homological features are effective for predicting adsorption, the larger improvements observed for self-diffusion highlight the potential of metric magnitude to capture local geometric information relevant to molecular transport.

\paragraph{Keywords}
{\small MOFs, metric magnitude, persistent homology, self-diffusion, gas adsorption.\par}

\footnotetext[1]
{ {\bf 2020 Mathematics Subject Classification.} Primary 55N31; Secondary 62J02, 68T05.}

\tableofcontents

\section{Introduction}

A spacious cavity in a metal--organic framework (MOF) can hold many gas molecules even when a narrow window slows their passage to the next cavity. Metal nodes and organic linkers shape both cavities and windows \cite{furukawa2013}. The Henry constant, the initial slope of the adsorption isotherm, is sensitive to strong binding sites. At higher pressures, the accessible pore volume also influences uptake. Pore connectivity and the barriers between cavities influence self-diffusion \cite{krishna2012}. Experiments and simulations are costly at scale. The CoRE MOF database \cite{chung2019} and high-throughput simulations \cite{orhan2022} supply structures and training data for machine learning models that screen MOFs for gas storage and separation.

MOFs with similar pore volumes and void fractions can differ in pore window width. Persistent homology tracks connected components, loops and cavities across scales \cite{edelsbrunner2002,zomorodian2005}. Barcodes record their lifetimes \cite{ghrist2008}, and Betti curves count them at each scale. Persistence diagrams are stable under small changes in the distance function \cite{cohensteiner2007}. Applications include comparing pore shapes \cite{lee2017}, predicting adsorption \cite{krishnapriyan2020,krishnapriyan2021} and screening MOFs with pore topology fingerprints \cite{yang2026pore}.

Grouping atoms by element gives Betti curves a chemical interpretation. Element-specific persistent homology helps predict protein--ligand binding affinities \cite{cang2018element}, and atom-specific persistent homology helps predict crystal formation energies \cite{jiang2021crystalline}. In MOFs, category-specific topological learning (CSTL) uses element-resolved persistent homology (ERPH) to describe how each group of atoms is distributed throughout the framework \cite{chen2025}. The interaction topological transformer (ITT) also models relationships between these groups \cite{chen2026}. Category-specific commutative algebra captures local coordination and the organization of the extended network \cite{khaemba2026commutative}. Linker orientations can vary from one metal node to another within a MOF, changing the shape of nearby windows. This makes metal sites natural centers for comparing local environments. Persistent Mayer homology describes these neighborhoods and complements ERPH \cite{khaemba2026}.

Metric magnitude measures the effective size of a point cloud at a chosen resolution \cite{leinster2013}. Through a blurred lens, two nearby lights look like one spot until they move farther apart. Similarly, the magnitude of two atoms increases smoothly from nearly one to nearly two with their separation \cite{meckes2013}. For compact Euclidean sets, its growth at finer resolutions relates to the Minkowski dimension \cite{meckes2015}. Graph magnitude uses shortest-path distances \cite{leinster2019} and equals the graded Euler characteristic of magnitude homology \cite{hepworth2017}. Magnitude homology extends to enriched categories, metric spaces \cite{leinster2021} and hypergraphs \cite{bi2024hypergraph}. Recent work studies weighted barcodes for persistent magnitude homology and the stability of magnitude profiles on expanding neighborhoods \cite{bi2026persistent}.

Magnitude weights reveal image edges \cite{adamer2024}, and magnitude curves quantify diversity in learned representations \cite{limbeck2024}. Persistent magnitude curves derived from barcodes \cite{govc2021} help predict relative energies and orbital energy gaps of \textit{closo}-carboranes \cite{bi2024carboranes}. Protein $B$-factor models use magnitude weights computed from all $\mathrm{C}_{\alpha}$ atoms \cite{bi2025flexibility} or from local neighborhoods \cite{bi2026local}.

Betti curves help predict Henry constants and gas uptake in MOFs \cite{chen2025}. Yet a pore window can narrow enough to slow self-diffusion while adjacent cavities remain connected \cite{krishna2012}. Consider two neighbors at a common fixed distance from a metal atom. Widening the obtuse angle at the metal moves the neighbors farther apart. We prove that the magnitude of the three points increases strictly, even though the radial atom counts and ordinary alpha persistence barcodes remain unchanged. For larger neighborhoods, we vary the radius while keeping the resolution fixed. Each step then measures how much the newly included atoms add to the effective size of the neighborhood. An atom close to one already present may add little, while an isolated atom can contribute nearly one. Two sites can therefore have different magnitude curves even when their values nearly coincide at the outermost radius.

In this work, we introduce a metal-centered metric magnitude (MCMM) model to predict adsorption and self-diffusion of nitrogen and oxygen in MOFs. To our knowledge, this is the first application of metric magnitude to MOF property prediction. We show how to compute the entire radial curve with one Cholesky factorization per site and atom group. At each radius, the lower and upper magnitude quartiles summarize variation across sites. Gradient boosting combines these quartiles with mean local Betti curves and ERPH. We evaluated MCMM on eight tasks using simulated data for 5,595 MOFs. Mean test \Rtwo{} reached 0.815 across the four self-diffusion tasks. For both gases, MCMM's gains over ERPH on matched splits were larger for self-diffusivity at infinite dilution than for the Henry constant. At a radius of 10~\AA{}, both magnitude quartiles for non-hydrogen atoms correlated negatively with the pore-limiting diameter (Spearman's $\rho=-0.71$). This association persisted after adjustment for atom counts. These results suggest that magnitude complements Betti curves by capturing local packing relevant to gas transport.

Section~\ref{sec:results} presents the results and their relation to pore geometry. Section~\ref{sec:conclusions} summarizes the findings. Section~\ref{sec:methods} details the methods and proofs.

\section{Results and discussion}
\label{sec:results}

\begin{figure}[!htbp]
\centering
\includegraphics[width=.94\linewidth]{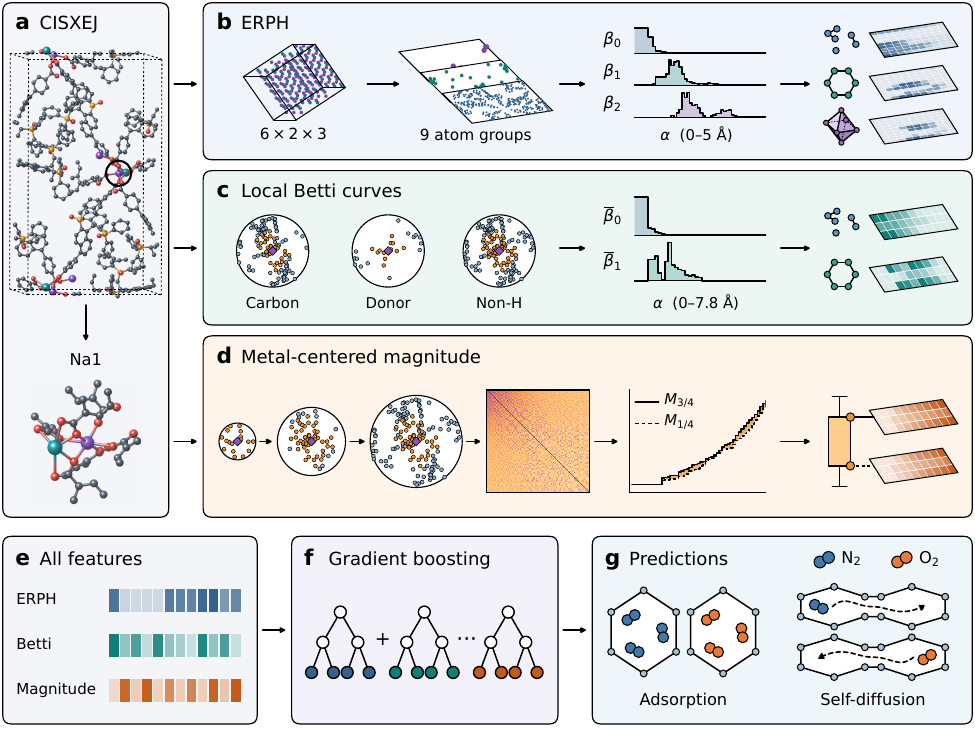}
\caption{Overview of MCMM, from crystal structure to gas property predictions. \textbf{a}~CISXEJ with Na1 circled and H atoms hidden. \textbf{b}~Replicated metal sites, three atom groups and all-atom Betti curves up to 5~\AA{} (full range, 0--24.9~\AA{}). Symbols denote connected components, loops and cavities. \textbf{c}~Three 10~\AA{} neighborhoods and mean Betti curves for the non-hydrogen channel. Each Betti curve is scaled to its maximum. \textbf{d}~Expanding balls, the similarity matrix and magnitude quartiles across six sites. In \textbf{c,d}, orange and blue neighbors lie within and beyond 6~\AA{} of Na1, respectively. The grids in \textbf{b--d} show atom groups by row and radius intervals by column. \textbf{e}~The combined vector has 7,290 features. \textbf{f}~Gradient boosting combines decision trees. \textbf{g}~Adsorption and self-diffusion of \NT{} and \OT{}.}
\label{fig:workflow}
\end{figure}

Figure~\ref{fig:workflow} shows how MCMM combines framework topology with local geometry around metal sites. For a given framework (Fig.~\ref{fig:workflow}a), element-resolved persistent homology (ERPH) tracks connected components, loops and cavities in different atom groups (Fig.~\ref{fig:workflow}b). Local Betti curves count components and loops in a fixed neighborhood of each metal (Fig.~\ref{fig:workflow}c). Metric magnitude measures how the effective size of the neighborhood changes as its radius increases (Fig.~\ref{fig:workflow}d). For each of three groups (carbon, potential donors and non-hydrogen atoms), the model uses the mean Betti curves and the lower and upper magnitude quartiles, $M_{1/4}$ and $M_{3/4}$, across distinct sites. The combined features (Fig.~\ref{fig:workflow}e) serve as inputs to separate gradient boosting models (Fig.~\ref{fig:workflow}f) for adsorption and self-diffusion of \NT{} and \OT{} (Fig.~\ref{fig:workflow}g).

\subsection{Predictive performance for adsorption and self-diffusion}

MCMM achieved a mean test \Rtwo{} of 0.815 across the four self-diffusion tasks. Among the four published benchmarks, the highest mean is 0.803 for the ERPH-based model of Chen et al.~\cite{chen2025}. At infinite dilution, both gases also show gains over ERPH on matched splits.

The eight tasks cover 40,716 simulated values for 5,595 MOFs \cite{orhanData,orhan2022}. For each gas, the targets are the Henry constant (\KH{}), uptake ($q$), and self-diffusivity at 1~bar (\Done{}) and at infinite dilution (\Dinf{}). All eight tasks use the same similarity function, $e^{-td}$, for atoms separated by distance $d$, with $t=0.25$~\invA{}. We report the coefficient of determination (\Rtwo{}), mean absolute error (MAE) and root mean squared error (RMSE) on held-out data, averaged over ten splits and ten model seeds per split (Section~\ref{sec:data}).

Test \Rtwo{} ranges from 0.81 to 0.87 for adsorption and from 0.80 to 0.83 for self-diffusion (Table~\ref{tab:main}). For both gases, the mean absolute error in diffusivity is lower at 1~bar than at infinite dilution.

\begin{table}[!htbp]
\tabhead
\caption{Performance of MCMM at $t=0.25$~\invA{}. SD is the sample standard deviation of test \Rtwo{} across ten splits, each averaged over ten model seeds. Test errors are in $10^{-7}$~mol\,kg$^{-1}$\,Pa$^{-1}$ for \KH{}, $10^{-2}$~mol\,kg$^{-1}$ for $q$ and $10^{-5}$~\Du{} for \Done{} and \Dinf{}.}
\label{tab:main}
\begin{tabular*}{\linewidth}{@{\extracolsep{\fill}}lrrrrr@{}}
\toprule
Task & MOFs & Test \Rtwo & SD & MAE & RMSE\\
\midrule
Henry constant (\NT) & 4,745 & 0.81 & 0.02 & 4.87 & 7.19 \\
Henry constant (\OT) & 5,031 & 0.85 & 0.01 & 4.72 & 7.18 \\
Uptake (\NT) & 5,126 & 0.81 & 0.02 & 4.79 & 7.11 \\
Uptake (\OT) & 5,253 & 0.87 & 0.01 & 4.31 & 6.56 \\
\midrule
Self-diffusivity (\NT, 1~bar) & 5,061 & 0.81 & 0.02 & 3.26 & 4.41 \\
Self-diffusivity (\OT, 1~bar) & 5,221 & 0.83 & 0.03 & 3.14 & 4.40 \\
Self-diffusivity (\NT, infinite dilution) & 5,187 & 0.82 & 0.02 & 3.60 & 4.93 \\
Self-diffusivity (\OT, infinite dilution) & 5,092 & 0.80 & 0.02 & 3.24 & 4.43 \\
\bottomrule
\end{tabular*}
\end{table}

Table~\ref{tab:literature} compares published scores on each study's own test sets. The benchmarks include descriptor-based models (Source), the interaction topological transformer with and without pretraining (ITT and Scratch), and category-specific topological learning (CSTL) based on ERPH. For adsorption, ITT has the highest test \Rtwo{} for both Henry constants and for \NT{} uptake. For \OT{} uptake, ITT and MCMM both score 0.87 to two decimal places.

\begin{table}[!htbp]
\tabhead
\caption{Test \Rtwo{} on each study's own test sets for Source, Scratch and ITT~\cite{chen2026}, CSTL (ERPH)~\cite{chen2025} and MCMM. Bold marks all maxima at the displayed precision. Diffusion means use the published precision for benchmarks and unrounded scores for MCMM.}
\label{tab:literature}
\begin{tabular*}{\linewidth}{@{\extracolsep{\fill}}lrrrrr@{}}
\toprule
Task & Source & Scratch & ITT & CSTL & MCMM\\
\midrule
Henry constant (\NT) & 0.70 & 0.80 & \textbf{0.82} & 0.80 & 0.81 \\
Henry constant (\OT) & 0.74 & 0.85 & \textbf{0.86} & 0.83 & 0.85 \\
Uptake (\NT) & 0.71 & 0.82 & \textbf{0.83} & 0.79 & 0.81 \\
Uptake (\OT) & 0.74 & 0.85 & \textbf{0.87} & 0.85 & \textbf{0.87} \\
\midrule
Self-diffusivity (\NT, 1~bar) & 0.76 & 0.77 & \textbf{0.81} & 0.80 & \textbf{0.81} \\
Self-diffusivity (\OT, 1~bar) & 0.74 & 0.71 & 0.76 & 0.82 & \textbf{0.83} \\
Self-diffusivity (\NT, infinite dilution) & 0.76 & 0.78 & \textbf{0.82} & 0.80 & \textbf{0.82} \\
Self-diffusivity (\OT, infinite dilution) & 0.78 & 0.75 & 0.79 & 0.79 & \textbf{0.80} \\
\midrule
Diffusion mean & 0.760 & 0.750 & 0.795 & 0.803 & \textbf{0.815} \\
\bottomrule
\end{tabular*}
\end{table}

\begin{figure}[!tp]
\centering
\includegraphics[width=\linewidth]{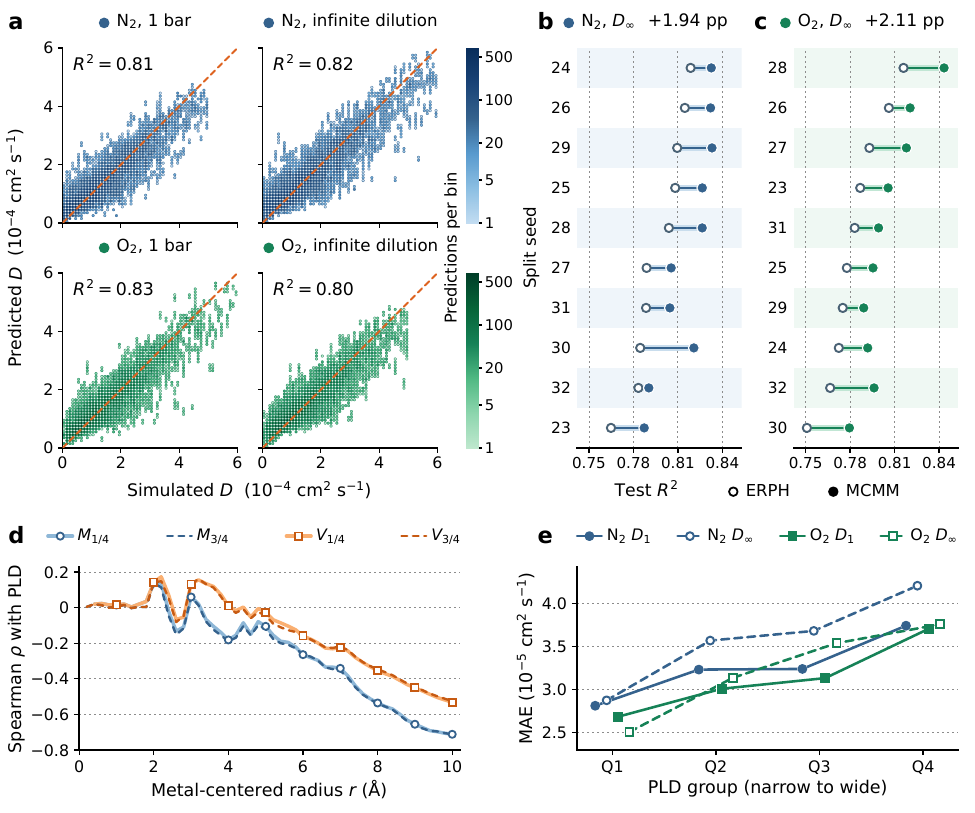}
\caption{Self-diffusion predictions and pore geometry. \textbf{a}~Predicted and simulated diffusivities at 1~bar (left) and infinite dilution (right). The \NT{} maps (top) contain 50,700 and 51,900 predictions, and the \OT{} maps (bottom) contain 52,300 and 51,000. A framework can contribute predictions across splits and seeds. Each circle marks a nonempty bin spanning $10^{-5}$~\Du{} on each axis. Darker blue (\NT{}) and green (\OT{}) indicate higher counts on the same logarithmic scale. Dashed diagonals indicate exact agreement. \textbf{b,c}~Test \Rtwo{} at infinite dilution for \NT{} and \OT{}, respectively. Each line pairs ERPH (open) with MCMM (filled) on the same split, averaged over ten model seeds. Rows are sorted by ERPH score within each gas. The mean gains are in percentage points (pp). \textbf{d}~Spearman correlations with pore-limiting diameter (PLD) for the non-hydrogen channel across 5,595 MOFs. The two quartiles nearly coincide for each feature. \textbf{e}~Mean absolute error by PLD group. Training quartiles define groups from the narrowest (Q1) to the widest (Q4) pores.}
\label{fig:results}
\end{figure}

For \OT{} self-diffusion, MCMM has the highest test \Rtwo{} at both 1~bar (0.83) and infinite dilution (0.80). For \NT{}, its scores match those of ITT to two decimal places at 1~bar (0.81) and infinite dilution (0.82). At 1~bar, MCMM also has the lowest RMSE for both gases. Across all four diffusion tasks, it has the lowest mean MAE (3.313) and RMSE (4.543) among the models reporting each metric, in units of $10^{-5}$~\Du{} (Table~\SIref{tab:literature-errors}{S10}). Figure~\ref{fig:results} shows how prediction errors vary with simulated diffusivity and pore width.

At infinite dilution, we compared MCMM with ERPH on the same test frameworks, pairing predictions by gas, split and model seed. Adding magnitude and local Betti curves to ERPH increases mean test \Rtwo{} by 1.94 percentage points for \NT{} (Fig.~\ref{fig:results}b) and 2.11 for \OT{} (Fig.~\ref{fig:results}c). Both gases show gains on all ten splits.

On the same splits, adding the local features reduces RMSE from 5.19 to 4.93 for \NT{} and from 4.67 to 4.43 for \OT{}, in units of $10^{-5}$~\Du{}. Mean absolute error also decreases for both gases. At 1~bar, the comparison with ERPH relies on published scores.

For the Henry constant, adding the local features to ERPH increases mean test \Rtwo{} by 1.22 percentage points for \NT{} and 1.61 for \OT{} on matched splits. For both gases, the gain is smaller than that for self-diffusivity at infinite dilution.

Rescoring the original predictions on MOFs retained in all eight data sets gives a mean diffusion \Rtwo{} of 0.826. Excluding test cases that share a six-letter refcode prefix with a training structure gives 0.799. After this exclusion, MCMM retains its advantage over ERPH at infinite dilution for both gases on all ten splits (Section~\SIref{sec:overlap}{S4}).

Across all four tasks, MCMM tends to overpredict low diffusivities and underpredict high ones (Fig.~\ref{fig:results}a and Table~\SIref{tab:errors}{S5}). This bias matters when screening for fast diffusers, although the error groups here are defined by simulated diffusivity.

\subsection{Sensitivity to kernel scale and site aggregation}
\label{sec:scale}

The kernel scale $t$ controls how rapidly similarity decays with distance. Across the four \NT{} tasks, mean test \Rtwo{} was 0.810 at both $t=0.25$ and $0.50$~\invA{}, compared with 0.809 when $t$ was selected on the validation set of each split. These small differences support using a common scale without establishing a unique optimum (Tables~\SIref{tab:scales}{S6} and~\SIref{tab:selection}{S7}).

At larger $t$, magnitude approaches the point count. Increasing $t$ from 0.25 to 4~\invA{} reduces the similarity of two atoms separated by 4~\AA{} from $e^{-1}$ to $e^{-16}$. Over this range, test \Rtwo{} for \NT{} drops by 0.41 percentage points at 1~bar and 0.51 at infinite dilution.

At $t=0.25$~\invA{}, replacing the site minimum with both quartiles raises mean diffusion \Rtwo{} by 0.15 percentage points (Table~\ref{tab:other}). All four task means increase, though only four splits favor the quartiles for \OT{} at 1~bar. For the \NT{} Henry constant, the minimum leads by 0.23 percentage points and wins on nine splits (see also Section~\SIref{sec:scale}{S6}).

\begin{table}[!htbp]
\tabhead
\caption{Test \Rtwo{} at $t=0.25$~\invA{}. Minimum and MCMM add local Betti means and the indicated magnitude summary to ERPH. Daggers denote published CSTL scores~\cite{chen2025}. Other scores use matched splits. $\Delta_{\rm min}$ is MCMM minus Minimum in percentage points before rounding. The last column counts splits favoring MCMM over Minimum.}
\label{tab:other}
\begin{tabular*}{\linewidth}{@{\extracolsep{\fill}}lrrrrr@{}}
\toprule
Task & ERPH & Minimum & MCMM (Quartiles) & $\Delta_{\rm min}$ & Splits\\
\midrule
Henry constant (\NT) & 0.79 & 0.81 & 0.81 & $-0.23$ & 1/10 \\
Henry constant (\OT) & 0.84 & 0.85 & 0.85 & $+0.04$ & 6/10 \\
Uptake (\NT) & 0.79\rlap{$^{\dagger}$} & 0.81 & 0.81 & $+0.04$ & 6/10 \\
Uptake (\OT) & 0.85\rlap{$^{\dagger}$} & 0.87 & 0.87 & $-0.09$ & 4/10 \\
\midrule
Self-diffusivity (\NT, 1~bar) & 0.80\rlap{$^{\dagger}$} & 0.81 & 0.81 & $+0.14$ & 7/10 \\
Self-diffusivity (\OT, 1~bar) & 0.82\rlap{$^{\dagger}$} & 0.83 & 0.83 & $+0.03$ & 4/10 \\
Self-diffusivity (\NT, infinite dilution) & 0.80 & 0.81 & 0.82 & $+0.26$ & 8/10 \\
Self-diffusivity (\OT, infinite dilution) & 0.78 & 0.80 & 0.80 & $+0.17$ & 7/10 \\
\bottomrule
\end{tabular*}
\end{table}

\subsection{Relationship between metric magnitude and pore geometry}
\label{sec:pores}

In NEXXEV, two donor neighborhoods have identical point counts at all 50 cutoffs and identical sampled Betti curves, although their full barcodes differ. At 8.6~\AA{}, both contain 27 points, yet their magnitudes are 5.70 and 5.87. The incoming atoms have similar distances to the metals but different nearest-neighbor distances (Section~\SIref{sec:featcheck}{S2}). At 10~\AA{}, the difference in magnitude is only 0.0012, so the outermost cutoff alone would obscure this contrast.

At fixed radial counts, widening the angle between two neighbors can increase magnitude while preserving the full barcode (Proposition~\ref{prop:angle}). In a pore, tighter packing can increase both the number of atoms and their pairwise similarities. These effects can partly offset each other.

The pore-limiting diameter (PLD) is the diameter of the largest sphere that can pass through the framework along a continuous path. After model selection, we compared PLD across all 5,595 MOFs~\cite{orhan2022} with the magnitude and count quartiles $M_p(r)$ and $V_p(r)$, using the same sites and interpolation rule.

The association with PLD is strongest in the non-hydrogen channel, which includes both metal and linker atoms. As the radius increases from 4 to 10~\AA{}, the Spearman correlation between $M_{1/4}$ and PLD changes from $-0.18$ to $-0.71$ (Fig.~\ref{fig:results}d). At 10~\AA{}, the upper magnitude quartile also gives $-0.71$. The corresponding correlations for the lower and upper point-count quartiles are $-0.53$ and $-0.52$, respectively. After adjustment for the corresponding count ranks, the partial rank correlations remain negative at $-0.58$ for $M_{1/4}$ and $-0.59$ for $M_{3/4}$ (Table~\SIref{tab:rho}{S8}). Thus, higher magnitude tends to accompany narrower openings even after accounting for atom counts.

In all four diffusion tasks, MAE rises from the narrowest to the widest PLD group (Fig.~\ref{fig:results}e). The largest increase occurs for \NT{} at infinite dilution, from 2.88 to 4.21 in units of $10^{-5}$~\Du{}. The mean simulated diffusivity rises from 7.96 to 23.69 in the same units (Table~\SIref{tab:groups}{S9}). The increase in MAE therefore coincides with an increase in the scale of the target property.

\subsection{Physical interpretation and limitations}

The narrowest opening along a connected path can restrict how quickly a gas molecule moves between cavities. At infinite dilution, a molecule traverses these openings without interacting with other gas molecules. The gains over ERPH for both gases under these conditions are consistent with the sensitivity of magnitude to the arrangement of atoms around a pore. At finite loading, competition for space and interactions between gas molecules can also affect mobility \cite{krishna2012}.

The observed correlation with PLD may depend on the choice of MOFs. A single metal-centered neighborhood cannot establish connectivity through the periodic crystal or determine the free-energy barrier for crossing a window.

The Henry constant is particularly sensitive to sites where the gas binds strongly. At finite pressure, uptake also depends on loading and accessible volume. The atom groups used in MCMM provide limited information about charge, polarization and binding energies, which may help explain the smaller gains for the Henry constant.

Model rankings depend on the test populations. The original screening favors cases with smaller errors in the screening models. Overlapping splits and exploratory inspection of test scores also limit the conclusions. Holding out entire framework families and evaluating independent transport measurements would test transfer to new structures and experimental conditions.

\section{Conclusions}
\label{sec:conclusions}

High gas uptake in a MOF does not guarantee rapid diffusion. The arrangement of metal nodes and organic linkers determines the space available for adsorption and the width of the windows between cavities. Even when the cavities remain connected, small changes in atomic spacing at a window can hinder molecular motion. Predicting both properties from a crystal structure therefore requires information about local geometry as well as pore connectivity.

In this work, we introduced the metal-centered metric magnitude (MCMM) model to predict adsorption and self-diffusion of nitrogen and oxygen in MOFs. To our knowledge, this is the first application of metric magnitude to MOF property prediction. At a fixed resolution, magnitude tracks the effective size of the atomic neighborhood as it expands around each metal site. The lower and upper quartiles of these curves summarize variation among sites. MCMM combines these features with mean local Betti curves and element-resolved persistent homology (ERPH) in a gradient boosting model. Across the four self-diffusion tasks, MCMM achieved a mean test \Rtwo{} of 0.815. The corresponding means for the four published benchmarks ranged from 0.750 to 0.803 on their respective test sets.

Betti curves already provide useful information for predicting Henry constants and gas uptake. On matched splits, adding metal-centered magnitude and local Betti curves to ERPH yielded larger gains for self-diffusivity at infinite dilution than for the Henry constant. At infinite dilution, MCMM outperformed ERPH on all ten matched splits for both gases. Pore geometry offers a possible explanation. Across 5,595 MOFs, both magnitude quartiles for non-hydrogen atoms within 10~\AA{} of metal sites correlated negatively with the pore-limiting diameter (Spearman's $\rho=-0.71$). The association persisted after adjustment for atom counts, suggesting that magnitude captures local packing patterns relevant to molecular transport. These results suggest that MCMM could help screen MOFs for both high gas uptake and rapid diffusion before more costly simulations or experiments.

\section{Methods}
\label{sec:methods}
\label{sec:representation}

\subsection{Metric magnitude and local geometry}

For a finite metric space $(X,d)$ with $X=\{x_1,\ldots,x_n\}$ and $t>0$, a weighting is a solution of $Zw=\one$, where $Z_{ij}=\exp[-t\,d(x_i,x_j)]$. If a weighting exists, its sum is the magnitude at scale $t$ \cite{leinster2013}. This sum is well defined even if two weightings $w,w'$ exist, since symmetry gives $\one^\top w=(w')^\top Zw=(w')^\top\one$. For distinct points in Euclidean space, the exponential distance matrix is strictly positive definite \cite{meckes2013}. The weighting is then unique and

\begin{equation}
 Z_{ij}=e^{-t\|x_i-x_j\|_2},\qquad
 Zw=\one,\qquad M(X;t)=\sum_i w_i=\one^\top Z^{-1}\one .
 \label{eq:mag}
\end{equation}
Rigid motions preserve all distances. Reordering the points permutes the weights and leaves their sum unchanged. For two points separated by $d$, the magnitude is $2/(1+e^{-td})$. The pair contributes nearly one effective point for $td\ll 1$ and nearly two for $td\gg 1$.

A three-point example illustrates how magnitude and ordinary alpha persistence respond to a change in the angle between two neighbors. Let $K_\alpha(X)$ denote the alpha complex at radius $\alpha$. In general position, it is the nerve of the closed balls of radius $\alpha$ intersected with their respective Voronoi cells \cite{edelsbrunner1994}. In ordinary homology over a field, each persistence interval in degree $k$ contributes to $\beta_k(\alpha;X)$ from its birth up to, but excluding, its death. Intervals of zero length contribute nothing and are omitted.

\begin{proposition}
\label{prop:angle}
Let $X_s=\{O,A,B\}$ with $OA=OB=d>0$ and $\sqrt{2}d<s=AB<2d$. As $s$ varies, the counts in every closed ball centered at $O$ and the ordinary alpha persistence barcodes of $X_s$ in all degrees remain unchanged. For every $t>0$ and every cutoff $r\ge d$, the magnitude of the points in the ball increases strictly with $s$.
\end{proposition}

For $a=e^{-td}$ and $b=e^{-ts}$, the magnitude is
\begin{equation}
 M(X_s;t)=1+\frac{2(1-a)^2}{1+b-2a^2}.
 \label{eq:three}
\end{equation}
As the angle at $O$ widens, $b$ decreases while $a$ remains fixed. The two neighbors thus contribute more to the total magnitude even though the barcodes stay the same. Section~\SIref{sec:derivations}{S1} of the Supporting Information gives the proof.

\begin{figure}[!htbp]
\centering
\includegraphics[width=\linewidth]{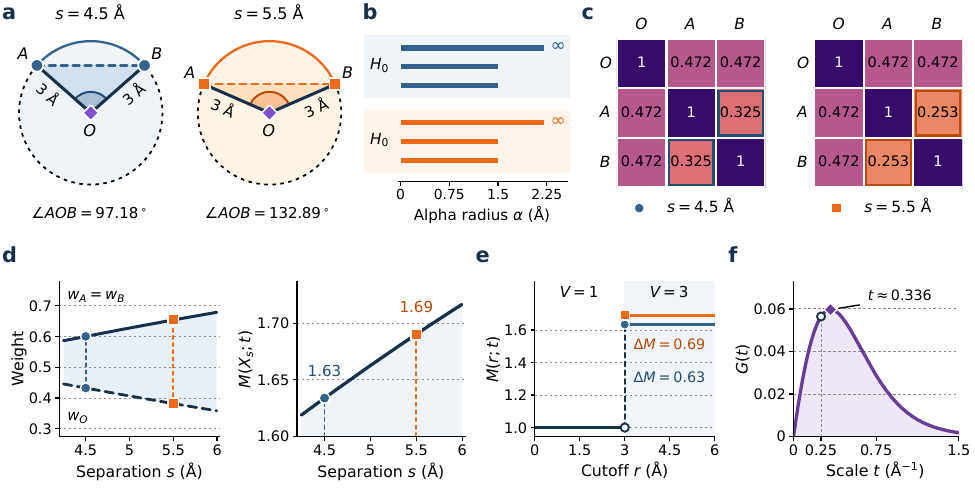}
\caption{Angular sensitivity of metal-centered magnitude. \textbf{a} Both neighbors lie 3~\AA{} from $O$ (diamond). Their separation $s$ is 4.5~\AA{} (blue circles) or 5.5~\AA{} (orange squares). \textbf{b} The $H_0$ barcodes coincide and no cycle persists. \textbf{c} Similarity matrices in the same order as in \textbf{a}. Outlines mark the entries that change. \textbf{d} Weights (left) and their sum (right) as $s$ varies. \textbf{e} Radial magnitude curves with the same point counts $V$. Panels \textbf{c--e} use $t=0.25$~\invA{}. \textbf{f} Magnitude difference \mbox{$G(t)=M(X_{5.5};t)-M(X_{4.5};t)$}. The circle marks the model scale and the diamond marks the peak for this pair.}
\label{fig:triangles}
\end{figure}

For $d=3$~\AA{}, widening $\angle AOB$ from $97.18^\circ$ to $132.89^\circ$ (Fig.~\ref{fig:triangles}a) leaves the two finite $H_0$ intervals unchanged (Fig.~\ref{fig:triangles}b). At $t=0.25$~\invA{}, only the similarity between the neighbors changes (Fig.~\ref{fig:triangles}c). Their combined weight increases more than the central weight decreases, raising the magnitude from 1.63 to 1.69 (Fig.~\ref{fig:triangles}d). The radial curves diverge when both neighbors enter at 3~\AA{} (Fig.~\ref{fig:triangles}e). The difference peaks near $t=0.336$~\invA{} and tends to zero at both extremes of the scale (Fig.~\ref{fig:triangles}f).

\subsection{Metal-centered magnitude curves}
\label{sec:metal}

Each combination of metal site and chemical channel yields a radial magnitude curve. Following Khaemba et al.~\cite{khaemba2026}, we use main-group, transition and inner-transition metals as anchors. Let $x_a$ denote an anchor position, $\Lambda$ the translation lattice, and $e_j$ the element at position $x_j$ in the unit cell. In channel $c$ with partner set $S_c$, the translated point cloud is
\begin{equation}
 P_{a,c}=\{0\}\cup\{x_j+\ell-x_a\mid \ell\in\Lambda,\ e_j\in S_c,\
        0<\|x_j+\ell-x_a\|_2\le 10\,\text{\AA}\}.
 \label{eq:cloud}
\end{equation}
The first channel contains carbon neighbors and the second contains potential donor atoms (N, O, S, Se, P, F, Cl, Br and I). The third channel includes every non-hydrogen atom, including neighboring metals and periodic copies of the anchor within the cutoff. All distances are Euclidean after expanding periodic images. We merge coincident sites of the same species within $10^{-8}$~\AA{}.

Within one framework and one channel, two environments belong to the same class if a bijection preserves the anchor, element labels and pairwise distances rounded to units of $10^{-6}$~\AA{}. Rounding is used for class comparison. Magnitude uses the retained Cartesian coordinates. The first member of each class serves as its representative. There are 20,025 carbon, 20,040 donor and 22,223 non-hydrogen representatives, totaling 62,288 across all channels. Each framework has at least one in every channel. A class contributes once regardless of how often it occurs in the unit cell.

For a representative environment $P_{a,c}$, define
\begin{equation}
 X_{a,c}(r)=P_{a,c}\cap\overline B(0,r),\qquad
 V_{a,c}(r)=|X_{a,c}(r)|,\qquad M_{a,c}(r;t)=M(X_{a,c}(r);t).
 \label{eq:radial}
\end{equation}
The curves give total magnitude without normalization by $V_{a,c}(r)$. The cutoff $r$ determines which atoms contribute. The parameter $t$ sets the inverse length used in the similarity kernel. At $t=0.25$~\invA{}, a separation of 4~\AA{} gives similarity $e^{-1}$ regardless of $r$. Each curve samples the same radii $r=0.2,0.4,\ldots,10$~\AA{} at fixed $t$.

For a fixed site and channel, we suppress the indices $a,c$ in Eq.~\eqref{eq:radial}.

\begin{proposition}
\label{prop:chol}
Let $P=\{x_1,\ldots,x_n\}\subset\mathbb R^3$ be an $n$-point set with $0=\|x_1\|_2\le\cdots\le\|x_n\|_2$. For $t>0$, let $Z=(e^{-t\|x_i-x_j\|_2})_{i,j=1}^n$ and let $Z=LL^\top$ be its Cholesky factorization. Set $y=L^{-1}\one_n$. Then, for every $r\ge 0$,
\begin{equation}
 M(r;t)=M\bigl(P\cap\overline B(0,r);t\bigr)=\sum_{i=1}^{V(r)}y_i^2,\qquad V(r)=\bigl|P\cap\overline B(0,r)\bigr|.
 \label{eq:prefix}
\end{equation}
\end{proposition}

\begin{proof}
Fix $r\ge 0$ and put $m=V(r)$. By the ordering of $P$, $X(r)=\{x_1,\ldots,x_m\}$. Let $L_m$ denote the leading $m\times m$ principal submatrix of $L$. Since $L$ is lower triangular, the similarity matrix of $X(r)$ is $L_mL_m^\top$ and $(y_1,\ldots,y_m)^\top=L_m^{-1}\one_m$. Equation~\eqref{eq:mag} therefore gives
\[
 M(r;t)=\one_m^\top(L_mL_m^\top)^{-1}\one_m
       =\|L_m^{-1}\one_m\|_2^2
       =\sum_{i=1}^{m}y_i^2. \qedhere
\]
\end{proof}

A single factorization and triangular solve yield the entire curve. Since $M(0;t)=1$ and each new point contributes $y_i^2\ge 0$, $M(r;t)$ is nondecreasing in $r$. Points at the same radius enter together. Their individual squared terms can depend on the order within the group, but their sum is invariant.

When a single point enters, let $A$ denote the similarity matrix of the previous points and $z$ the vector of similarities between them and the new point. The magnitude increment is
\begin{equation}
 \Delta M=\frac{(1-z^\top A^{-1}\one)^2}{1-z^\top A^{-1}z}.
 \label{eq:schur}
\end{equation}
Here $z^\top A^{-1}\one$ is the weighted similarity of the new point to the existing set. The denominator is positive by the Schur complement (Section~\SIref{sec:derivations}{S1}). In particular, a point far from every existing point has $z$ close to zero and contributes approximately one. For a fixed finite set, $M(r;t)\to V(r)$ as $t\to\infty$.

For $n$ points in the largest ball, computing the full curve requires $O(n^3)$ operations and $O(n^2)$ memory. A change in $t$ requires a new factorization. Section~\SIref{sec:featcheck}{S2} compares this calculation with direct solves at individual radii.

\subsection{Magnitude quartiles and homology features}
\label{sec:erph}

For both global and local point clouds, the Betti numbers are $\beta_k(\alpha;P)=\dim H_k(K_\alpha(P);\mathbb F_{11})$. For degenerate inputs, we use a Delaunay triangulation. Each squared filtration value $u$ corresponds to the radius $\sqrt{\max(0,u)}$.

Element-resolved persistent homology (ERPH) describes the global structure of a finite replicated cell \cite{chen2025,khaemba2026}. For lattice vector $a_i$, the replication count is $\max(1,\operatorname{round}(64\,\text{\AA}/\|a_i\|_2))$. From this cell, we construct nine point clouds, one for each of eight element groups and one containing all atoms. The first two groups contain main-group metals and transition or inner-transition metals, respectively. The remaining groups comprise metalloids (B, Si, Ge, As, Sb, Te, Po), halogens (F, Cl, Br, I, At), H, C, the pair N and P, and the set O, S and Se. For each cloud, we sample the Betti numbers in degrees 0, 1 and 2 at radii $0,0.1,\ldots,24.9$~\AA{}. An empty cloud contributes zeros. This gives $9\times3\times250=6{,}750$ global coordinates.

For the local topological curves, we hold each 10~\AA{} neighborhood $P_{a,c}$ fixed and sample its ordinary Betti numbers in degrees 0 and 1 at $\alpha=0,0.2,\ldots,7.8$~\AA{}. The cutoff $r$ in Eq.~\eqref{eq:radial} determines which atoms enter the magnitude calculation, while $\alpha$ determines which simplices are present on the full point set. In particular, $\beta_0(0;P_{a,c})$ equals the full vertex count.

Within each channel $c$, let $P_{1,c},\ldots,P_{K,c}$ be its $K$ representatives. At each filtration radius, the mean numbers of connected components and cycles are
\[
 \overline{\beta_k}(\alpha;c)
 =\frac{1}{K}\sum_{i=1}^K\beta_k(\alpha;P_{i,c}),\qquad k=0,1 .
\]

A mean can conceal variation between sites. At each radius, two quartiles describe the level and spread of the site distribution while giving less influence to isolated extremes than the minimum and maximum when many sites are present.

For magnitude, sort the $K$ values at fixed $r,t$ as $m_0\le\cdots\le m_{K-1}$. With $h=(K-1)p$, $j=\lfloor h\rfloor$ and $u=h-j$, we use the interpolated sample quantile \cite{hyndman1996}
\[
 M_p(r;t)=(1-u)m_j+u\,m_{\min(j+1,K-1)},\qquad
 p\in\{1/4,3/4\}.
\]

Site ranks can change with radius. We use $\operatorname{IQR}_M=M_{3/4}-M_{1/4}$ only to describe the spread across sites. Grouping the features by type, we write the MCMM feature vector as

\begin{equation}
 \mathrm{ERPH}\ \oplus\ \overline{\beta_0}\ \oplus\
 \overline{\beta_1}\ \oplus\ M_{1/4}(\,\cdot\,;t)\
 \oplus\ M_{3/4}(\,\cdot\,;t).
 \label{eq:main}
\end{equation}

The Betti means add $3\times2\times40=240$ coordinates and the quartiles add $3\times2\times50=300$, giving 7,290 features. Section~\SIref{sec:training}{S3} gives the column order used for training.

\begin{figure}[!htbp]
\centering
\includegraphics[width=\linewidth]{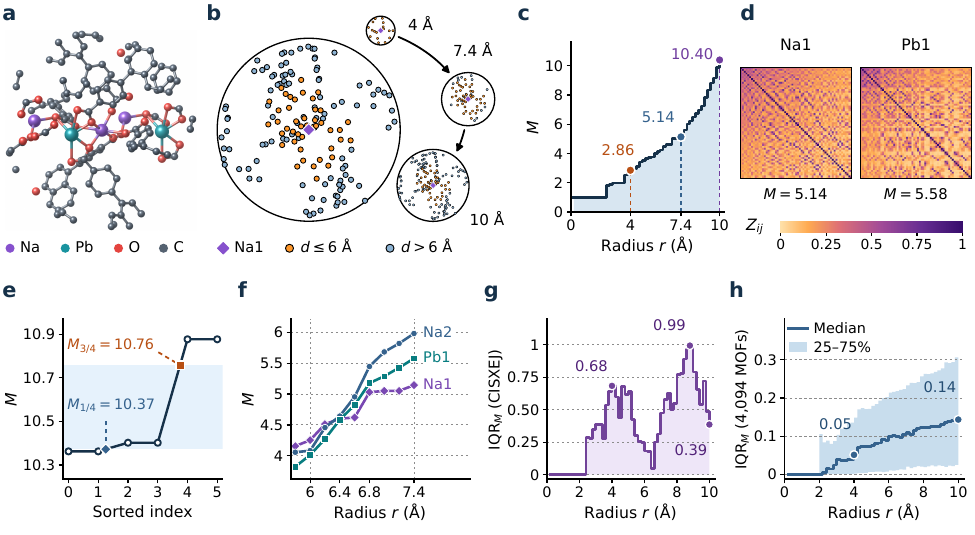}
\caption{Metal-centered magnitude for non-hydrogen atoms at $t=0.25$~\invA{}. Panels \textbf{a--g} show CISXEJ. \textbf{a} Atoms around Na1 with distance-based contacts. \textbf{b} Orange and blue points lie within and beyond 6~\AA{} of Na1 (diamond), respectively. Cutoffs increase clockwise. \textbf{c} Na1 magnitude at 50 radii. \textbf{d} Radially ordered similarity matrices at 7.4~\AA{} on a common scale. \textbf{e} Quartiles at 10~\AA{} interpolated at indices 1.25 and 3.75. \textbf{f} Magnitudes at three sites as their order changes. \textbf{g} Interquartile range across all six sites. \textbf{h} Median and 25th--75th percentile band of these ranges across 4,094 MOFs with multiple representatives.}
\label{fig:env}
\end{figure}

In CISXEJ, the neighborhood of Na1 grows from 18 atoms at 4~\AA{} to 149 at 10~\AA{} (Fig.~\ref{fig:env}a,b), and its magnitude rises from 2.86 to 10.40 (Fig.~\ref{fig:env}c).

At 7.4~\AA{}, both Na1 and Pb1 have 61 points in their neighborhoods, yet their similarity matrices differ (Fig.~\ref{fig:env}d), giving magnitudes of 5.14 and 5.58. The quartiles across all six sites at 10~\AA{} are 10.37 and 10.76 (Fig.~\ref{fig:env}e and Table~\SIref{tab:example}{S1}).

Na1 ranks above Na2 and Pb1 at 6~\AA{} and below both at 7.4~\AA{} (Fig.~\ref{fig:env}f). Across all six sites, $\operatorname{IQR}_M$ peaks at 0.99 at 8.8~\AA{} and falls to 0.39 at 10~\AA{} (Fig.~\ref{fig:env}g).

For the 4,094 MOFs with multiple non-hydrogen representatives, the median $\operatorname{IQR}_M$ rises from 0.05 at 4~\AA{} to 0.14 at 10~\AA{} (Fig.~\ref{fig:env}h). The remaining 1,501 MOFs have one representative per channel, so their two quartiles coincide at every radius.

\subsection{Data sets, reference models and evaluation}
\label{sec:data}

We matched all-solvent-removed CoRE MOF 2019 structures \cite{chung2019} to the nitrogen and oxygen simulations of Orhan et al.~\cite{orhanData,orhan2022}. The original table contains all eight properties for 5,607 MOFs. Orhan et al.\ screened the frameworks separately for each property using prediction errors. We retained the original order within each screened data set. The data sets range in size from 4,745 to 5,253 structures. Together, they provide 40,716 property values for 5,595 distinct frameworks (Table~\ref{tab:main}). The eight tasks therefore differ in sample composition as well as in response.

For an adsorption isotherm $q(p)$ at fixed temperature, the Henry constant $\KH=\lim_{p\to0}q(p)/p$ measures the initial slope. At finite pressure, the uptake $q$ is the amount of gas adsorbed per unit mass of framework. The adsorption uptakes of \NT{} and \OT{} are expressed in mol\,kg$^{-1}$. The released uptake tables do not specify the simulation temperature or pressure. Here, 1~bar labels the finite-loading self-diffusion data.

Self-diffusion characterizes the long-time growth of the mean-squared displacement of a tagged molecule. In three dimensions, the scalar coefficient is
\[
 D=\lim_{\tau\to\infty}
 \frac{\mathbb E\|X(\tau)-X(0)\|_2^2}{6\tau},
\]
where $X$ is the unwrapped molecular position. At 1~bar, the coefficient \Done{} describes motion at the corresponding loading. At infinite dilution, interactions between gas molecules become negligible, and \Dinf{} describes the diffusion of a single gas molecule through the MOF pores. We fitted a separate regression model for each gas and property, using the same structural features whenever a framework appeared in multiple data sets.

Source denotes the descriptor-based models of Orhan et al.~\cite{orhan2022}, with scores from Table~1 of Chen et al.~\cite{chen2026}. Their Table~S6 reports results for the pretrained interaction topological transformer (ITT) and its counterpart trained from scratch (Scratch). For CSTL, we use the 10\% test scores in Table~2 of Chen et al.~\cite{chen2025}. ERPH denotes the nine-group representation in Section~\ref{sec:erph} and our baseline trained on these features alone.

Each published score refers to the structures and partitions of the original study. For a direct comparison, we trained MCMM and the ERPH baseline on identical splits for the Henry constant and infinite-dilution self-diffusivity of each gas. For all eight tasks, a 7,140-feature control replaces the two magnitude quartiles with the site minimum at each radius while retaining ERPH and both mean Betti curves.

For each task, we generated ten random splits, allocating approximately 80\% of the frameworks to training, 10\% to validation and 10\% to testing. We fitted ten gradient boosting models \cite{friedman2001} per split. All feature sets for a given task used the same partitions and model seeds.

Input features and target properties were standardized separately using the means and standard deviations of the training set. No logarithmic transformation was applied to the target properties. Predictions were converted back to the original units before evaluation.

Test \Rtwo{} was the primary metric. We averaged \Rtwo{}, MAE and RMSE separately over the ten model seeds within each split and then over the ten splits. Each diffusion task contributed equally to the overall mean. We used unrounded scores for our models and the most precise published values for each benchmark. Differences in \Rtwo{} are reported in percentage points ($100\,\Delta R^2$). Split wins are descriptive because test sets can overlap. Section~\SIref{sec:training}{S3} gives the training parameters and metric definitions.

The main analysis used $t=0.25$~\invA{} for both gases. For \NT{}, we also examined eight scales between 0.01 and 4~\invA{} with all other settings fixed (Section~\SIref{sec:scale}{S6}).

\section*{Data and code availability}

All data and code needed to reproduce the results of this study are available at\\ {\urlstyle{same}\url{https://github.com/Wanyingbear/magnitude_MOF_reproducibility}}.

\section*{Supporting Information}

Proof of Proposition~\ref{prop:angle}, magnitude calculations, site examples, training and evaluation details, sensitivity analyses, pore-size correlations and diffusion benchmarks (PDF)

\section*{Acknowledgments}

This work was supported in part by the National Natural Science Foundation of China (NSFC Grant No. 12401080), the Science and Technology Research Program of Chongqing Municipal Education Commission (Grant No. KJQN202601151), and the Scientific Research Foundation of Chongqing University of Technology. Zhigang Wang was supported by the Natural Science Foundation of the Heilongjiang Province of China (No. LH2024A015).

\section*{Declaration of AI use}
The main ideas and methods of this paper originated with the authors. AI tools (including Codex, ChatGPT, and Astra 6.3) were used to assist in writing code, including code for generating figures, and in refining the language of the manuscript. The authors reviewed and verified all AI-assisted content and take full responsibility for the final manuscript.

\setlength{\bibsep}{5pt plus 1pt minus 1pt}
\bibliographystyle{plain}
\bibliography{references}
\end{document}